\documentclass[12pt,a4paper,reqno]{amsart}
\usepackage{fullpage}
\usepackage{amsmath,amssymb,amsthm,mathtools}
\usepackage{microtype,booktabs,enumitem,xcolor}
\usepackage{MnSymbol}
\usepackage[colorlinks=true,linkcolor=blue!60!black,citecolor=blue!60!black,urlcolor=blue!60!black]{hyperref}
\numberwithin{equation}{section}
\allowdisplaybreaks[1]
\AtBeginDocument{\setlength{\abovedisplayskip}{8pt plus 2pt minus 2pt}\setlength{\belowdisplayskip}{8pt plus 2pt minus 2pt}\setlength{\abovedisplayshortskip}{4pt plus 2pt}\setlength{\belowdisplayshortskip}{5pt plus 2pt minus 1pt}}
\newtheorem{theorem}{Theorem}[section]
\newtheorem{lemma}[theorem]{Lemma}

\theoremstyle{remark}
\newtheorem{remark}[theorem]{Remark}
\newcommand{\Z}{\mathbb Z}
\newcommand{\Q}{\mathbb Q}

\usepackage{mathrsfs}
\newcommand{\G}{\mathcal R}

\begin{document}
\title{Ramanujan's Unclosed Asymptotic Expansion and Exact $5$-adic Valuations}
\author{Nian Hong Zhou}
\address{School of Mathematics and Statistics, Guangxi Normal University, Guilin 541004, Guangxi, P. R. China}
\email{nianhongzhou@outlook.com; nianhongzhou@gxnu.edu.cn}
\date{}

\begin{abstract}
We prove Ramanujan's assertion of nontermination for the logarithmic asymptotic expansion of series (C) in his last letter to Hardy at $q\to1^-$. More precisely, every positive even-degree coefficient $a_{2r}$ satisfies $v_5(a_{2r})=-2r-v_5((2r)!)$. The proof combines the classical asymptotics of the two Rogers--Ramanujan functions with a parameter recurrence and polynomial dependence of the asymptotic coefficients. Apart from classical analytic input, it uses only elementary congruences, binomial interpolation and formal series recurrences. The method also applies to a family of rational parameters.
\end{abstract}
\maketitle
\section{Introduction}
In his last letter to Hardy, dated 12 January 1920, Ramanujan contrasted the closed exponential asymptotics of theta-type Eulerian series with the behavior of more general $q$-series. This distinction formed part of the motivation for his introduction of mock theta functions. His contrasting example, series (C) in the letter \cite{Letter}, is
\[
\G(q)=\sum_{n\ge0}\frac{q^{n(n+1)/2}}{(q;q)_n^2},\qquad |q|<1,
\]
where $(a;q)_n=\prod_{0\le k<n}(1-aq^k)$, with the usual infinite-product convention, and 
$$(a,b;q)_n=(a;q)_n(b;q)_n.$$ 
At $q=e^{-t}\to1^-$, the exponential asymptotics in question take the form
\begin{equation}\label{ramform}
\G(e^{-t})\sim\sqrt{\frac{t}{2\pi\sqrt5}}\exp\left(\frac{\pi^2}{5t}+\sum_{j\ge1}a_jt^j\right).
\end{equation}
The nontermination assertion addressed here is that the series in the exponent has infinitely many nonzero coefficients. Ramanujan gave no proof in his letter. This is in sharp contrast to the two Rogers--Ramanujan functions, for which the corresponding logarithmic expansions terminate at degree one. Our aim is to prove nontermination of the exponent in \eqref{ramform}.

\medskip

Watson \cite{Watson} and McIntosh \cite{McIntosh95,McIntosh98,McIntosh} studied related asymptotic phenomena. For general asymptotic expansions of Eulerian series, see the author's earlier preprint \cite{Zhou2017}; for asymptotic transformations obtained through theta-function identities and companion $q$-series, see the more recent preprint \cite{Zhou2026}. To the best of our knowledge, no complete proof of this nontermination assertion has previously been given. Parry \cite{Parry} attempted to establish it through divergence of the normalized asymptotic series. However, the passage to the infinite-order integrand in equation (5.5) of \cite{Parry} is not justified by the fixed-order estimates of Proposition 3.3 or by the identity theorem: convergence of the integrated coefficient series does not imply convergence of the underlying integrand expansion. Our argument instead proves nonvanishing directly and, more strongly, determines the exact $5$-adic valuation of every positive even-degree coefficient.

Put $K=\Q(\sqrt5)$. For rational $x$, let $v_5(x)$ be the exponent of $5$ in its numerator minus that in its denominator, with $v_5(0)=+\infty$. For $x,y\in\Q$ define
\[
v_5(x+y\sqrt5)=\min\{v_5(x),v_5(y)+1/2\}.
\]
For rational $c\ne0$ and $u\in K$, the definition gives $v_5(cu)=v_5(c)+v_5(u)$. Write 
$$R=\{x+y\sqrt5:x,y\in\Q,\ v_5(x),v_5(y)\ge0\}.$$ 
Congruence modulo $\sqrt5$ in $R$ means that the difference belongs to $\sqrt5 R$; equivalently, the rational parts agree modulo $5$.
\begin{theorem}\label{main}
For every integer $N\ge1$, as $t\to0^+$,
\[
\G(e^{-t})=\sqrt{\frac{t}{2\pi\sqrt5}}\exp\!\left(\frac{\pi^2}{5t}+\sum_{j=1}^N a_jt^j+O(t^{N+1})\right),
\]
where $a_j\in K$, $a_1=1/(8\sqrt5)$, and, for every $r\ge1$,
\begin{equation}\label{residue}
5^{2r}(2r)!a_{2r}\equiv
\begin{cases}1,&r\text{ odd},\\3,&r\text{ even}\end{cases}
\pmod{\sqrt5}.
\end{equation}
In particular,
\begin{equation}\label{val}
v_5(a_{2r})=-2r-v_5((2r)!).
\end{equation}
Thus every positive even-degree coefficient is nonzero.
\end{theorem}
The main idea is to recover information at $b=1/2$ from the two classical specializations $b=0,1$. Section 2 introduces the parameter family and establishes polynomial dependence of its asymptotic coefficients. Section 3 propagates the classical initial values by a difference equation and extends the resulting congruence by Newton interpolation. Section 4 transfers this congruence to logarithmic coefficients and proves the theorem. No explicit high-order saddle-point coefficients are needed.

\subsection*{Methodology}

The present work builds on the author's earlier investigations
of $q$-series \cite{Zhou2017,Zhou2026}. The author began studying
the asymptotic expansion of series (C) in 2018. Although explicit
expressions for the coefficients $a_i$ were obtained, their
rapidly increasing complexity made it difficult to identify
general patterns.

Recent advances in artificial intelligence enabled the author
to revisit the problem. ChatGPT (OpenAI) was used extensively
for exploratory computations, the formulation and testing of
conjectures, and the development of mathematical proofs, as
well as for literature searches and manuscript preparation.

The final proofs combine classical asymptotic formulae,
polynomial interpolation, elementary congruences and formal
power series techniques. All arguments are presented explicitly
and can be checked independently of the AI tool. The author
has verified the mathematical arguments and takes full
responsibility for the results.

\section{Watson's transformation and polynomial asymptotics}
Put $q=e^{-t}$ and, for real $b$, define
\[
A_b(t)=\sum_{n\ge0}\frac{q^{n^2+bn}}{(q;q)_n},\qquad Q=\frac{\sqrt5-1}{2}.
\]
The classical transformation associated with Watson \cite{Watson} gives the exact identity
\begin{equation}\label{reduction}
\G(e^{-t})=\frac{A_{1/2}(2t)}{(q;q)_\infty}.
\end{equation}
All sums below are absolutely convergent for $|q|<1$. For an independent verification, Euler's two product expansions give
\[
(q;q)_\infty\G(q)=\sum_{m\ge0}q^{m(m+1)/2}
\sum_{k=0}^m\frac{(-1)^k}{(q;q)_k(q;q)_{m-k}}.
\]
The inner sum is the coefficient of $z^m$ in $1/(z^2;q^2)_\infty$, so only even $m$ contribute, giving \eqref{reduction}. Thus the problem reduces to the logarithmic asymptotics of the one-parameter family $A_b(t)$ at $b=1/2$.
\begin{lemma}\label{poly}
There are polynomials $P_j(X)\in K[X]$, with $P_0=1$ and $\deg P_j\le2j$, such that for each fixed rational $b$,
\begin{equation}\label{asym}
A_b(t)\sim 5^{-1/4}Q^{b-1/2}e^{\pi^2/(15t)}M_b(t).
\end{equation}
Here $M_b(t)=\sum_{j\ge0}P_j(b)t^j\in K[[t]]$ is formal. Here and below an asymptotic series is understood in the Poincar\'e sense, with remainder $O(t^{N+1})$ after normalization and truncation at degree $N$.
\end{lemma}
\begin{proof}
Apply \cite{VZ} with rank one and parameters $(A,B,C)=(2,b,0)$. The saddle equation is 
$$1-Q=Q^2.$$ 
In the notation of that theorem,
\[
\xi=\frac{Q}{1-Q},\qquad \lambda=2+\xi=\frac{\sqrt5}{Q}.
\]
The Rogers dilogarithm value $L(Q)=\pi^2/10$ gives the exponential rate 
$$L(1)-L(Q)=\pi^2/15.$$ 
The leading factor is
\[
\frac{Q^b}{\sqrt{\lambda(1-Q)}}=5^{-1/4}Q^{b-1/2}.
\]

In the notation of that theorem, the remaining formal series is 
$$e^{-\gamma t}(1+\sum_{j\ge1}c_jt^j),$$ 
where $\gamma=(1+2\xi)/24\in K$. The coefficient $c_j$ is the normalized Gaussian integral of $D_{2j}(b,\xi,y)$, a rational polynomial in its three arguments. In the defining generating function for $D_k$, the parameter $b$ occurs through $\exp(by\sqrt t)$ only, so its degree in $b$ is at most $k$. Gaussian integration replaces $y^{2h}$ by $(2h-1)!!\lambda^{-h}$ and odd powers by zero. Since $\xi,\lambda^{-1}\in K$, this proves $c_j\in K[b]$ and $\deg_b c_j\le2j$. Multiplication by $e^{-\gamma t}$ preserves both properties. This gives \eqref{asym}.
\end{proof}

\section{Elementary congruences and polynomial interpolation}
Write 
$$\Z_{(5)}=\{a/c\in\Q:5\nmid c\}$$ 
and $\varpi=\sqrt5$. By the definition in the introduction, 
$$R=\Z_{(5)}+\sqrt5\Z_{(5)}.$$ 
Reduction modulo $\varpi$ respects addition and multiplication since $(\sqrt5)^2=5$. Note that 
$$Q^{-1}=1+Q,\quad Q\equiv2\quad \text{and}\quad Q^2\equiv4\pmod\varpi.$$ 
Define
\[
B_j(X)=5^j j!P_j(X).
\]
Let $G(q)$ and $H(q)$ denote the classical Rogers--Ramanujan functions,
\[
G(q)=\frac{1}{(q,q^4;q^5)_\infty}=A_0(t),\qquad
H(q)=\frac{1}{(q^2,q^3;q^5)_\infty}=A_1(t).
\]
Their classical modular transformation formulae (see \cite[pp.~133--134]{McIntosh95}; see also \cite[Corollary 1.4]{Katsurada}) give, as $t\to0^+$,
\begin{align*}
G(e^{-t})&=5^{-1/4}Q^{-1/2}e^{\pi^2/(15t)-t/60}
 (1+O(e^{-4\pi^2/(5t)})),\\
H(e^{-t})&=5^{-1/4}Q^{1/2}e^{\pi^2/(15t)+11t/60}
 (1+O(e^{-4\pi^2/(5t)})).
\end{align*}
Comparison with \eqref{asym} gives $M_0(t)=e^{-t/60}$ and $M_1(t)=e^{11t/60}$ as formal series. Consequently,
\begin{equation}\label{initial}
 B_j(0)=(-1/12)^j,\qquad B_j(1)=(11/12)^j.
\end{equation}
\begin{theorem}\label{arith}
For every $b\in\Z_{(5)}$ and $j\ge0$,
\begin{equation}\label{cong}
B_j(b)\in R,\qquad B_j(b)\equiv(1-b)2^j+b3^j\pmod\varpi.
\end{equation}
For $b=1/2$ one has the stronger integrality $B_j(1/2)\in\Z[1/6,\sqrt5]$.
\end{theorem}
\begin{proof}
Cancellation of $1-q^n$ in the defining sum gives the exact identity
\[
A_b(t)-A_{b+1}(t)=e^{-(b+1)t}A_{b+2}(t).
\]
By uniqueness of asymptotic expansions, \eqref{asym} implies
\[M_b=QM_{b+1}+Q^2e^{-(b+1)t}M_{b+2}.\]
 Solving for $M_{b+2}$ and comparing coefficients yields
\begin{equation}\label{rec}
B_j(b+2)=Q^{-2}\sum_{k=0}^j\binom jk[5(b+1)]^k\bigl(B_{j-k}(b)-QB_{j-k}(b+1)\bigr).
\end{equation}
The initial values \eqref{initial} and induction on the nonnegative integer $b=m$, simultaneously for all $j$, show that all $B_j(m)$ lie in $\Z[1/6,\sqrt5]$. Reducing \eqref{rec} modulo $\varpi$ leaves only $k=0$, and gives
\[
B_j(m+2)-2B_j(m+1)+B_j(m)\equiv0\pmod\varpi.
\] The initial values reduce to $2^j,3^j$, respectively. Hence \eqref{cong} holds for every nonnegative integer $m$.

The crucial point is that $B_j$ is a polynomial over $K$, not necessarily over $R$. The case $j=0$ is immediate; assume $j\ge1$. To transfer the congruence to rational parameters, put
\[
f(X)=B_j(X)-(1-X)2^j-X3^j.
\]
All its nonnegative integer values lie in $\varpi R$. Newton's interpolation formula gives
\[
f(b)=\sum_{h=0}^{2j}\Delta^h f(0)\binom bh.
\]
Here $\Delta f(X)=f(X+1)-f(X)$. Each finite difference lies in $\varpi R$. For $b\in\Z_{(5)}$, the binomial coefficient $\binom bh$ belongs to $\Z_{(5)}$: indeed, choose a nonnegative integer $m$ congruent to $b$ modulo $5^{v_5(h!)+1}$. The products of the $h$ consecutive factors at $b$ and $m$ are congruent modulo this power, so division by $h!$ preserves integrality at $5$. Hence $f(b)\in\varpi R$, proving \eqref{cong}.

For the stronger assertion apply the same Newton formula to $B_j$ itself at $b=1/2$. Its finite differences belong to $\Z[1/6,\sqrt5]$, and for $h\ge1$,
\[
\binom{1/2}{h}=\frac{(-1)^{h-1}C_{h-1}}{2^{2h-1}},
\]
where $C_{h-1}$ is an integer Catalan number. This proves the assertion.
\end{proof}

\section{An elementary recurrence for logarithmic coefficients}
\subsection{From coefficients to logarithmic coefficients}
Define 
$$\log M_b(t)=\sum_{j\ge1}d_j(b)t^j\quad \text{and} \quad \kappa_j(b)=5^jj!d_j(b).$$ 
Put $U(z)=M_b(5z)$ and $V(z)=\log U(z)$. Thus
\[
U(z)=\sum_{n\ge0}B_n(b)\frac{z^n}{n!},\qquad
V(z)=\sum_{n\ge1}\kappa_n(b)\frac{z^n}{n!}.
\]
Comparing coefficients in $U'=UV'$ gives
\begin{equation}\label{cum}
\kappa_n(b)=B_n(b)-\sum_{k=1}^{n-1}\binom{n-1}{k-1}\kappa_k(b)B_{n-k}(b).
\end{equation}
This integer-coefficient recurrence shows inductively that $\kappa_n(b)\in R$ and that its residue modulo $\varpi$ depends only on the residues of $B_1(b),\ldots,B_n(b)$. All formal series operations take place in characteristic zero.
\begin{theorem}\label{general}
For $b\in\Z_{(5)}$ with residue $\bar b\notin\{0,1\}$ and every $r\ge1$,
\[
v_5(d_{2r}(b))=-2r-v_5((2r)!).
\]
More precisely, the residues of $\kappa_{2r}(b)$ are given by
\[
\begin{array}{c|cc}
\bar b & r\text{ odd}&r\text{ even}\\\hline
2,4&3&4\\3&4&3
\end{array}
\]
\end{theorem}
\begin{proof}
Introduce the elementary model
\[
F_b(z)=(1-b)e^{2z}+be^{-2z}.
\]
Its derivatives at zero are $(1-b)2^n+b(-2)^n$, which agree with $B_n(b)$ modulo $\varpi$ by \eqref{cong}. Applying the same integer recurrence \eqref{cum} to $F_b$ therefore gives
\[
\kappa_n(b)\equiv (\log F_b)^{(n)}(0)\pmod\varpi.
\]
It remains to compute these derivatives modulo $5$. Put $u=F_b'/F_b$; then $u'=4-u^2$ and $u(0)=2-4b$. Define integer polynomials $T_0(X)=X$ and
\[
T_{n+1}(X)=(4-X^2)T_n'(X).
\]
The chain rule gives $(\log F_b)^{(j)}(0)=T_{j-1}(2-4b)$ by induction. Direct calculation modulo $5$ gives
\[
\begin{aligned}
T_1&\equiv4-X^2,&T_2&\equiv2X+2X^3,\\
T_3&\equiv3+2X^2+4X^4,&T_4&\equiv X+4X^5,\\
T_5&\equiv T_1.&&
\end{aligned}
\]
The recurrence preserves polynomial congruences, so $T_{n+4}\equiv T_n\pmod5$ for $n\ge1$. Evaluating $T_1,T_3$ at $X=2-4\bar b$ gives the table. Since the residues are nonzero, the elementary definition of valuation gives $v_5(\kappa_{2r}(b))=0$, proving the assertion.
\end{proof}
\subsection{Completion of the proof}
\begin{proof}[Proof of Theorem \ref{main}]
By Watson's identity \eqref{reduction}, \eqref{asym}, and the Dedekind eta transformation,
\[
\G(e^{-t})\sim\sqrt{\frac{t}{2\pi\sqrt5}}\exp\left(\frac{\pi^2}{5t}-\frac{t}{24}\right)M_{1/2}(2t).
\]
The eta product has only an exponentially small relative error after its displayed leading factors. Taking formal logarithms yields\[ a_j=2^jd_j(1/2)\quad(j\ge2),\qquad a_1=2d_1(1/2)-1/24.\] Theorem \ref{general} applies because $1/2\equiv3\pmod5$, and $2^{2r}\equiv(-1)^r\pmod5$. The residue table in Theorem \ref{general} therefore gives \eqref{residue}, and hence \eqref{val}.

To obtain the linear coefficient, Lemma \ref{poly} gives $\deg P_1\le2$, while the initial values \eqref{initial} and \eqref{rec} determine its values at $0,1,2$. Quadratic interpolation gives
\[
P_1(b)=\frac{5-\sqrt5}{20}b^2+\frac{\sqrt5-1}{20}b-\frac1{60}.
\]
Since $d_1=P_1$, substitution gives $a_1=\sqrt5/40=1/(8\sqrt5)$. The asymptotic remainder follows from Lemma \ref{poly} and the ordinary finite-order logarithm expansion about $M_{1/2}(0)=1$.
\end{proof}
\begin{remark}
For odd $j\ge3$, the auxiliary function at $b=1/2$ is $F_{1/2}(z)=\cosh(2z)$. Its logarithm is even, so \eqref{cum} implies $5^jj!a_j\in\varpi R$. Consequently
\[
v_5(a_j)\ge -j-v_5(j!)+\tfrac12\qquad(j\text{ odd}).
\]
The case $j=1$ follows from the explicit value of $a_1$. By Legendre's formula, 
$$v_5(a_{2r})=-(10r-s_5(2r))/4,$$ 
where $s_5(n)$ is the base-$5$ digit sum. The theorem establishes nontermination of the logarithmic expansion, not divergence in the real or complex topology. The exact valuations describe a different, arithmetic property. The argument also applies to $q^{1/12}A_{1/2}(t)$ on the radial line, since the additional factor changes only the linear logarithmic coefficient.
\end{remark}
\subsection*{Acknowledgements}

This work was partially supported by the Guangxi Natural
Science Foundation (No.~2026GXNSFBA00640038) and the
National Natural Science Foundation of China
(No.~12661065).

\end{document}